\documentclass[12pt,a4paper]{article}
\usepackage[T1]{fontenc}
\usepackage[utf8]{inputenc}
\usepackage{lmodern,amsmath,amssymb,amsthm,booktabs,microtype,tikz,needspace}
\usepackage[left=20mm,right=20mm,top=21mm,bottom=21mm,footskip=26pt]{geometry}
\usepackage[font=small,labelfont=bf]{caption}
\usepackage[unicode,hidelinks]{hyperref}
\usepackage{orcidlink}
\hypersetup{
  pdftitle={A Characterization of Planarity by Nonexpansive Circle Retractions},
  pdfauthor={Ruiqi Zhao, Zishun Yuan, Zhihao Shi, Shiyun Jia, Qi Zhang, Ying Chao, Haoxuan Yang, Yuanzhe Guo}
}
\AtBeginDocument{\setlength{\abovedisplayskip}{8pt plus 2pt minus 3pt}%
\setlength{\belowdisplayskip}{8pt plus 2pt minus 3pt}}
\newcommand{\statement}[1]{\par\smallskip\Needspace{4\baselineskip}\noindent\textbf{#1}\enspace}
\newcommand{\step}[1]{\par\smallskip\Needspace{3\baselineskip}\noindent\textit{#1}\enspace}
\begin{document}
\begin{center}
{\fontsize{16}{19}\selectfont\bfseries A Characterization of Planarity by\\[2pt]
Nonexpansive Circle Retractions\par}
\vspace{0.8em}
{\fontsize{11}{14}\selectfont\normalfont
Ruiqi Zhao\textsuperscript{1,\,\orcidlink{0009-0003-7217-1319}},
Zishun Yuan\textsuperscript{2,\ensuremath{\dagger}},
Zhihao Shi\textsuperscript{3},
Shiyun Jia\textsuperscript{4},\\
Qi Zhang\textsuperscript{5},
Ying Chao\textsuperscript{6},
Haoxuan Yang\textsuperscript{7}, and
Yuanzhe Guo\textsuperscript{8}\par}
\vspace{0.4em}
{\fontsize{10}{12.2}\selectfont
\newcommand{\contactemail}[1]{\href{mailto:#1}{\textcolor{blue}{\nolinkurl{#1}}}}
\textsuperscript{\ensuremath{\dagger}}Corresponding Author\\[2pt]
\textsuperscript{1}\ The University of Tokyo, Tokyo, Japan, \contactemail{richard-zhao@g.ecc.u-tokyo.ac.jp}\\
\textsuperscript{2}\ Stony Brook University, SUNY Korea, Incheon, South Korea, \contactemail{yuan.zishun@stonybrook.edu}\\
\textsuperscript{3}\ Anhui Science and Technology University, Anhui, China, \contactemail{zhihao-shi@ahstu.edu.cn}\\
\textsuperscript{4}\ Shanghai Normal University Tianhua College, Shanghai, China, \contactemail{jia.shiyun@ahstu-fs.org}\\
\textsuperscript{5}\ Beijing University of Posts and Telecommunications, Beijing, China, \contactemail{zhangqi9008@bupt.edu.cn}\\
\textsuperscript{6}\ Anhui Science and Technology University, Anhui, China, \contactemail{2301260401@ahstu.edu.cn}\\
\textsuperscript{7}\ Anhui Science and Technology University, Anhui, China, \contactemail{yhx114514@ahstu.edu.cn}\\
\textsuperscript{8}\ Chang'an University, Xi'an, China, \contactemail{2023905652@chd.edu.cn}\par}
\end{center}

\begin{abstract}

Let \(G\) be a finite connected graph. Then \(G\) is planar if and only if, given any choice of strictly positive lengths on its edges, \(H_1(G; \mathbb{Z})\) is generated by the classes of simple circles admitting non-expansive retractions onto them. We give an affirmative answer to a question of Virk regarding shortest bases for \(H_1\) with coefficients in a field, and integral circle bases, when \(G\) is planar. On the other hand, if \(G\) is non-planar with \(n\) vertices, there exist positive integral edge-lengths, all at most \(\lfloor 4n/5\rfloor\), such that the quotient of integral first homology by the subgroup generated by these circles is infinite cyclic. With an increase of at most one in the bound above, we construct an integral edge metric for which the quotient remains infinite cyclic if each length is perturbed independently by less than \(1/\max\{7, n + 1\}\). We also determine how ties between shortest paths affect the quotient when edges are added. In general, the lengths of edges external to a subdivision of \(K_5\) or \(K_{3,3}\) are controlled by a breadth-first forest, and those internal to the subdivision by suitable changes of branch vertices. We classify the exceptional metrics on \(K_5\), and the lower bound of \(\lceil 3(n - 3)/4\rceil\) is shown by subdividing one edge only.
\end{abstract}

{\small\noindent\textbf{Keywords.} Planarity, metric graphs, nonexpansive retractions, integral homology, cycle bases.\par}

{\small\noindent\textbf{MSC 2020.} 05C10, 05C38, 05C12.\par}

\section{Introduction}

Let \(G\) be a finite connected graph, possibly with loops and multiple edges. Given
positive lengths \(w\) on the edges, there is an induced shortest-path metric on a
topological realization \(X_w\) of \(G\). We give a simple circle \(C\) its intrinsic
arclength metric. If there exists a 1-Lipschitz map \(r: X_w \to C\) which restricts to the
identity on \(C\), then \(C\) is called a retract circle of \(X_w\), or simply said to
retract. Define
\[
 \mathcal{R}_w(G) = \langle[C]:C\text{ retracts}\rangle_{\mathbb{Z}} \subseteq  H_1(G; \mathbb{Z}),\qquad Q_w(G) = H_1(G; \mathbb{Z})/\mathcal{R}_w(G).
\]
This subgroup is independent of the choice of orientation of \(C\). We will generally omit
the subscript \(w\) from the notation when there is no ambiguity. It was pointed out in [10,
Example 5.4] that elements of a shortest basis may fail to retract. Can all of \(H_1(G; \mathbb{Z})\) be generated by circles which do retract?

\statement{Main Theorem.}Let \(G\) be a finite connected graph. Then \(G\) is planar if and
only if \(\mathcal{R}_w(G) = H_1(G; \mathbb{Z})\) for all positive lengths \(w\). If \(G\) is
nonplanar with \(n\) vertices, then there exist positive integral lengths \(1 \le w_e \le B_n\), where
\[
 B_n = \min\{\max\{3,n-3\},\lfloor4n/5\rfloor\},\tag{1}
\]
such that \(Q_w(G) \cong \mathbb{Z}\). Hence, for this metric and any field \(F\), the
retract circles generate a codimension-1 subspace of \(H_1(G; F)\). Equivalently, for any
fixed field \(F\), \(G\) is planar if and only if the retract circles generate all of
\(H_1(G; F)\) for all positive lengths \(w\).

Any positive integral metric \(w\) with \(Q_w(G) \cong \mathbb{Z}\) will be called a
witness. Define \(W(n)\) to be the least integer such that any connected nonplanar graph
\(G\) on \(n\) vertices has a witness \(w\) with all \(w_e \le W(n)\). We show that, for
\(n \ge 5\),
\[
 \max\{3, \lceil 3(n - 3)/4\rceil \} \le W(n) \le B_n.\tag{2}
\]
The first quantity is the minimum possible maximum edge length in a witness for the graph
obtained from \(K_5\) by replacing one edge with a path of \(n - 4\) edges (Proposition
6.2); in particular, \(W(5) = W(6) = 3\). It follows from the Main Theorem that, given \(G\)
with \(n \ge 5\) vertices, one only needs to test generation for the \((B_n)^{e(G)}\) ways
of assigning integral lengths between 1 and \(B_n\) to the edges, where \(e(G)\) is the
number of edges, to determine planarity. Furthermore, by Proposition 5.7, every connected
nonplanar graph admits an explicit open box of positive real lengths throughout which
\(Q_w(G) \cong \mathbb{Z}\).

[10, Proposition 5.2] gives a necessary shortest-basis condition for a circle to retract,
and [10, Theorem 5.7] shows in particular that all shortest essential loops retract. It is
conjectured there ([10, Conjecture 5.6]) that all elements of a shortest basis retract,
provided \(G\) is planar. In Corollary 2.3 we show this is true with coefficients in an
arbitrary field, and further, that all circles in a shortest integral circle basis retract.
We discuss the compatibility of these results, and the effect of equal lengths, below.

For planar \(G\) and integral lengths, the discrete retraction problem onto a circle \(C\)
was studied in [8] and [5, \S3]. At stretch one, these problems are easily seen to be
equivalent: subdivide all edges of \(G\) into edges of length 1, first multiplying all
lengths by a suitable positive integer if necessary to ensure \(\operatorname{length}(C) \ge 3\). Suppose \(\operatorname{length}(C) = k\). Rounding arclength down modulo \(k\) on \(C\)
sends any two points at distance at most 1 to equal or adjacent vertices, since one can
choose lifts differing by at most 1. Hence, rounding the images of the vertices of the
subdivided graph under a 1-Lipschitz retraction onto \(C\) defines a discrete retraction;
conversely, any discrete retraction extends 1-Lipschitzly to \(X_w\) by mapping the edges at
constant speed along shortest arcs. In terms of cuts, the relevant cuts are characterized by
pairwise minimum cuts in [2, Theorem 3.4]; see also [1, 6, 7]. Here we find it convenient to
use the Gomory-Hu tree [4] to track coordinates relative to an integral circle basis, and so
allow arbitrary positive lengths.

As in the example of Akopyan [10, Example 5.4], our examples include a loop too short to go
twice around the desired circle. We ensure that there is such a loop for each of the two
Kuratowski graphs, and that the retract circles generate the kernel of a single primitive
integral functional. However, as we discuss in \S3, addition of even a sufficiently long
edge may destroy this kernel description, since differences of shortest return paths can
impose additional relations in the quotient \(Q_w(G)\). In general, one can often vary the
real lengths by small generic perturbations to eliminate these competing shortest paths;
however, with small integral lengths we must allow ties.

Accordingly, \S4 determines conditions on relative lengths, and \S5 controls ties and bounds
the required lengths, including those outside the subdivision. The latter includes
minimizing the maximum number of edges in a branch, to allow for one exceptionally long
branch, and completes the proof of the Main Theorem. Finally, \S6 gives the classification
and lower bound.

\section{Calibration}

Fix orientations on the edges of \(G\) and let \(\Lambda\) denote \(H_1(G; \mathbb{Z})\),
regarded as the group of integral flows. We also identify a circle with its associated flow.
For \(z \in \Lambda\), write \(N(z) = \sum_e w_e |z_e|\), so \(N(C) = \ell(C)\) if \(C\)
is a circle.

By a circle basis we mean a basis of the form \(\{[C]\}\) for a collection of oriented
simple circles. In particular, over \(\mathbb{Z}\) it is a basis of the free abelian group.
The fundamental circles associated to the edges outside any spanning tree form an integral
circle basis, which gives a basis over any prescribed field after reduction of the
coordinates. Given any circle basis, we list the lengths of its members in nondecreasing
order. In this section we show that, if \(G\) is planar, one and the same list is minimal in
each coordinate, in sum and lexicographically.

A functional is integral if it is integral on integral flows, extended linearly to all real
flows. The value of an integral functional on any closed walk is its period.

The following criterion is analogous to White's result [9, Theorem 4] on the minimum
Lipschitz constant of a map in a given homotopy class. If a closed walk maps to a circle of
length \(a\) with integral period \(j\), its image must have length at least \(a|j|\). Our
proof is elementary and includes the requirement of fixing the target circle.

\statement{Lemma 2.1.}Let \(C\) be a simple circle. Then \(C\) retracts if and only if there
exists an integral functional \(\alpha\) on \(\Lambda\) such that
\[
 \alpha(C) = 1\qquad \text{and}\qquad \ell(C) |\alpha(A)| \le \ell(A)\quad \text{for all simple circles } A.\tag{3}
\]
Any such \(\alpha\) is a calibration. In particular, if an integral functional takes values
only \(0, \pm 1\) on simple circles, then all shortest circles of nonzero value retract.

\step{Proof.}Write \(a\) for \(\ell(C)\). Parametrize \(C\) by \(\mathbb{R}/a\mathbb{Z}\)
according to arclength. Lifting a retraction along each edge gives increments \(\omega_e\)
with \(|\omega_e| \le w_e\). Since it maps into a circle, all its periods are multiples of
\(a\), and its period on \(C\) is \(a\). Hence the increments \(\omega_e/a\) induce an
integral functional satisfying (3).

On the other hand, any real flow may be written without cancellation as a sum of positive
multiples of directed simple circles. Orienting the nonzero edges according to the signs of
the flow, successively subtract the minimum flow on a directed simple circle to eliminate at
least one edge at a time. It follows that \(a|\alpha(z)| \le N(z)\) for all real flows
\(z\). By Hahn-Banach there is a cochain \(\omega\) extending \(a\alpha\) from the real
cycle space, with \(|\omega_e| \le w_e\). Since all periods are multiples of \(a\),
integrating \(\omega\) from a fixed basepoint modulo \(a\), at constant speed along each
edge, defines a map to \(C\). It is 1-Lipschitz, and equality on \(C\) forces positive unit
speed there. Rotating appropriately, we get a retraction. The final assertion follows by
multiplying \(\alpha\) by \(-1\) if necessary.

\statement{Proposition 2.2.}Given any positive lengths on a planar connected graph, there
exists an integral circle basis \(b_i\) with dual calibrations \(\alpha_i\) satisfying, for
every simple circle \(C\),
\[
 \alpha_i(C) \in \{0, \pm 1\},\qquad \text{and}\qquad \alpha_i(C) \ne 0 \ \text{implies}\  \ell(b_i) \le \ell(C).
\]
\step{Proof.}Embed \(G\) in the sphere, and assign integers \(f\) to the faces. Let \(df\)
be the boundary of the corresponding 2-chain. On each oriented edge, \(df\) is the
difference of the values on the adjacent faces, left minus right. All integral flows arise
in this way since \(H_1(S^2; \mathbb{Z}) = 0\), and \(f\) is unique up to adding a constant,
since the dual graph is connected. An edge which is a bridge in \(G\) corresponds to a loop
in the dual, and will occur in no cut.

Any minimal nonempty support of a flow is a circle. For gradients, the minimal supports are
bonds (nonempty cuts minimal under inclusion). For if \(f\) is non-constant, some
non-trivial level cut is nonempty and contained in the support of \(df\). It follows that
all signed circles are \(\pm d\mathbf{1}_S\) for some subset \(S\) of dual vertices, and so
their lengths are cut capacities.

Take a Gomory-Hu tree \(T\) of the dual graph with capacities \(w\). For each edge \(i = uv\) of \(T\), oriented towards \(v\), let \(S_i\) be the set of vertices in the component
of \(T - i\) containing \(v\). This determines a minimum \(u-v\) cut, and so a bond: if
either side were disconnected, moving a component containing neither \(u\) nor \(v\) to the
other side would reduce the cut capacity, by positivity. Write \(b_i = d\mathbf{1}_{S_i}\).
Then \(\alpha_i = f(v) - f(u)\) defines functionals on \(df\), dual to the \(b_i\). The
tree differences give integral coordinates on face values modulo constants. Finally,
\(\alpha_i(C)\) is nonzero precisely when the cut corresponding to \(C\) separates \(u\)
and \(v\), in which case it is \(\pm 1\) and the minimum-cut property gives \(\ell(b_i) \le \ell(C)\). This proves the result, and in particular (3).

\statement{Corollary 2.3.}If \(G\) is planar, the retract circles generate \(\Lambda\).
Moreover, \(C\) retracts if and only if it occurs in some minimum total length circle basis,
over \(\mathbb{Z}\) or over any one (and hence all) fields.

\step{Proof.}Fix any \(t\). Expanding in terms of the dual basis from Proposition 2.2 shows
that the circles of length less than \(t\) generate the same subgroup as the \(b_i\) of
length less than \(t\). This remains true over any field. Hence any independent set of
circles of length less than \(t\) has cardinality at most the number \(i\) such that \(\ell (b_i) < t\). Over \(\mathbb{Z}\), we may compute the rank over \(\mathbb{Q}\). Hence the
nondecreasing list of lengths of the \(b_i\) is minimal term-by-term. In particular, any
basis of minimum total length, or lexicographically minimum list of lengths, must coincide
with it term-by-term.

Now suppose \(C\) occurs in such a basis. The shorter members already have the full rank
available below \(\ell(C)\). Since the coordinates with \(\ell(b_i) > \ell(C)\) vanish on
\(C\), independence forces some \(\alpha_i\) to be nonzero on \(C\), with \(\ell(b_i) = \ell(C)\). On the other hand, if \(C\) retracts, then by Lemma 2.1 some integral
calibration is nonzero on \(C\) but zero on all shorter circles, so again some \(\alpha_i\)
is nonzero on \(C\) with \(\ell(b_i) = \ell(C)\). But then \(\alpha_i(C) = \pm 1\) and so
\(\alpha_i(C)\alpha_i\) calibrates \(C\). Replacing \(b_i\) by \(C\) has determinant \(\pm 1\) and preserves the list of lengths. In particular, the \(b_i\) all retract and generate
\(\Lambda\).

It is clear from the proof why it suffices to consider simple circles. Any closed edge walk
may be reduced to a sum of simple circles, of no greater total length, after cancellation.
More generally, given any rectifiable loop, straighten its edge traversals and omit
excursions returning to their entry point on an edge. There can be only finitely many full
edge traversals. Hence allowing all rectifiable loops would make no difference to the
subgroups generated by elements of strictly less than a given length. In particular, the
result for members of shortest bases is unchanged.

\section{Adding redundant edges}

Any retract circle is isometrically embedded, since a retraction cannot increase distances.
In particular, if \(C\) is a shortest circle containing an edge \(e\), it retracts, by
applying Lemma 2.1 to the coordinate functional on \(e\).

\statement{Theorem 3.1.}Let \(X\) be obtained from a connected metric graph \(Y\) by adding
edges \(e : u_e \to v_e\), each of length at least \(d_Y(u_e, v_e)\). For each \(e\) let
\(\mathcal{P}_e\) be the set of shortest paths in \(Y\) from \(v_e\) to \(u_e\), and choose
\(P_e \in \mathcal{P}_e\). Let \(C_e = e + P_e\) and, with \(J\) indexing all the added
edges, let \(B_J\) be generated by \([P - P_e]\) for \(e \in J\), \(P \in \mathcal{P}_e\).
With respect to the decomposition of \(H_1(X; \mathbb{Z})\) into \(H_1(Y; \mathbb{Z})\) and
direct sum over \(e\) of \(\mathbb{Z}C_e\),
\[
 \mathcal{R}(X) = (\mathcal{R}(Y) + B_J) \oplus \bigoplus_e \mathbb{Z}C_e.\tag{4}
\]
In particular, \(Q(X)\) is canonically isomorphic to \(H_1(Y; \mathbb{Z})/(\mathcal{R}(Y) + B_J)\). If all added lengths are strictly greater than the corresponding distances in \(Y\),
the only circles which retract are the old retract circles in \(Y\) and the \(e \cup P\),
\(P \in \mathcal{P}_e\).

\step{Proof.}Traverse each \(e\) at constant speed backwards along \(P_e\), and fix \(Y\)
pointwise. This gives a nonexpansive retraction \(p\) of \(X\) onto \(Y\). It induces the
projection onto \(H_1(Y; \mathbb{Z})\), since \(p_*C_e = 0\) and it is clear that we can
subtract appropriate multiples of \(C_e\) to eliminate all new edges. Any nonexpansive
retraction of \(Y\) onto an old circle extends to one of \(X\) by composition with \(p\).
Further, each \(P \in \mathcal{P}_e\) is a shortest path in \(X - e^\circ\), since composing
any shorter path with \(p\) would give a shorter path in \(Y\). Hence each \(e \cup P\)
retracts, and we may subtract appropriate multiples of these to obtain \(B_J\).

Conversely, let \(r : X \to C\) be a retraction, and write \(a = \ell(C)\). Since \(C\)
and \(Y\) are both isometrically embedded in \(X\), each new edge \(e\) in \(C\) has
\[
 \ell(P_e) = \min\{\ell(e), a - \ell(e)\}.
\]
If any such \(e\) has length at least \(a/2\), write \(C = e + A\). Then \(pA\) is a path
between the ends of \(P_e\) of length at most \(\ell(A) = \ell(P_e)\), and so \(p_*C = [pA - P_e] \in B_J\). Otherwise each new edge of \(C\) is the unique shortest arc in \(C\)
between its ends. The nonexpansive composition \(rp|_C\) fixes the ends of each such edge
and so fixes the whole edge: both distances from any point to the ends sum to at least the
length of the edge, so neither can be decreased, and uniqueness forces the image to lie on
the same shortest path. Thus \(rp|_C\) is the identity, \(p\) restricts to an isometry of
\(C\), and \(p \circ r|_Y\) is a nonexpansive retraction of \(Y\) onto \(p(C)\). This
establishes (4). If all lengths are strictly longer than the corresponding distances, any
new edge in \(C\) must have length greater than \(a/2\), so there can be at most one such
edge, and the rest of \(C\) is a shortest path in \(Y\).

\section{Two Möbius-band models}

We wish to ensure that filling the short retract circles leaves one generator \(U\), and
that there is a further circle \(D\) wrapping twice around \(U\). Provided \(D\) is
sufficiently short, no retraction can detect \(U\), since a map of degree two must traverse
its target twice. We describe two examples with this property, with integral comparisons of
lengths. In each example there are distinguished faces \(T_i\), one distinguished generator
\(U\), and a boundary circle \(D\), such that
\[
 H_1 = \bigoplus_i \mathbb{Z}T_i \oplus \mathbb{Z}U,\qquad D = 2U - \sum_i T_i.\tag{5}
\]
The functional \(\beta\) giving the coefficient of \(U\) in this decomposition will be
referred to as the winding number. All subscripts are taken modulo the obvious index set.

\subsection{\texorpdfstring{\(K_5\)}{K5}}

Let \(a_i : i \to i+1\) and \(b_i : i \to i+2\), \(i \in \mathbb{Z}/5\). Then
\[
 T_i = a_i + a_{i+1} - b_i,\qquad U = \sum_i a_i,\qquad D = \sum_i b_i,\qquad \beta(z) = (\sum_i z_{a_i} + 2\sum_i z_{b_i})/5.
\]
Substituting for the \(b_i\) in terms of the \(T_i\) shows that the remaining sum is a
multiple of \(U\), and summing over \(i\) gives (5). We shall consider various assignments
of three lengths \(A, X, M\). The perimeter edges all have length \(A\), \(b_0\) has length
\(X\), and the other \(b_i\) have length \(M\), where
\[
 A < M \le X < 2A,\qquad X + A < 2M.\tag{6}
\]
In particular all triangles satisfy the strict triangle inequality, and so each edge is the
unique shortest path between its endpoints. All other triangles consist of two diagonals and
one perimeter edge, and any circle with at least four edges has a chord shorter than either
complementary arc. Hence
\[
 \max_i \ell(T_i) = X + 2A < 2M + A = \min_S \ell(S),\qquad \ell(D)/2 = X/2 + 2M < 2M + A,\tag{7}
\]
where the minimum is over all triangles \(S\) other than the faces. Any circle with 4 or
more edges has length at least \(4A > X + 2A\). For example, we may take \(X = M = A + 1\)
for any \(A \ge 2\).

\subsection{\texorpdfstring{\(K_{3,3}\)}{K3,3}}

Let \(a_i : i \to i+1\), \(i \in \mathbb{Z}/6\), and \(b_i : i \to i+3\), \(i = 0, 1, 2\).
Then
\[
 \begin{aligned}
T_0 &= a_0 + b_1 - a_3 - b_0,&\qquad T_1 &= a_1 + b_2 - a_4 - b_1,\\
T_2 &= a_2 - b_0 - a_5 - b_2,&\qquad U &= a_0 + a_1 + a_2 - b_0.
\end{aligned}
\]
It is easy to check that \(D = \sum_i a_i\) and \(\beta(z) = \sum_i z_{a_i}/3\).
Contracting the \(b_i\), which are disjoint, gives a triangle with all three edges doubled.
The three corresponding differences are the \(T_i\), and the remaining triangle is \(U\).
Summing gives (5).

We describe two useful integral metrics. The first allows two long branches; the second
allows one very long branch, with shorter distances elsewhere.

\step{The cut metric.}First give the \(b_i\) integer length \(r \ge 1\), and all \(a_i\)
length \(B = r+1\). Increase the four edges in the cut determined by \(\{0, 3\}\) by an
integer \(d \ge 0\) (Figure 1). The faces then have length \(4r + 2\) before the increase.
Any other 4-cycle contains exactly one \(b_i\), and any 6-cycle contains at least three
\(a_i\). Deleting the cut leaves only \(T_1\) as a circle, so all other circles cross the
cut at least twice; each face crosses it at most twice and \(D\) four times. Hence if \(C\)
is not a face,
\[
 \max\{\max_i \ell(T_i), \ell(D)/2\} \le 4r + 2 + 2d < 4r + 3 + 2d \le \ell(C).\tag{8}
\]
Any two edges lie together on some 4-cycle, containing a \(b_i\) and crossing the cut at
most twice (the four cut-edges form two stars). Hence the shorter arc on such a 4-cycle
bounds the distance between any two points by \((4B + 2d - 1)/2 < \ell(D)/2\). In
particular, integer-point distances are at most \(2B + d - 1\).

\step{The metric with one long edge.}Next suppose that \(a_0\) is very long. We wish to
bound distances between the other vertices, and also from \(a_0\). Let \(K, b, c\) be
integers with \(K \ge 11\), \(1 \le c \le b\), \(3b \le K\), and \(c\) not congruent to
\(K\bmod 2\). Set
\[
 \begin{gathered}
(\ell(a_i)) = (K, x, y, z, y, x),\qquad (\ell(b_i)) = (b, b, c),\\
x = \lceil K/2\rceil  + 1,\qquad y = \lfloor K/2\rfloor  + b,\qquad z = K + 2 - 2b.
\end{gathered}\tag{9}
\]
Since \(x + y = K + b + 1\) and \(z + 2b = K + 2\), \(\ell(D)/2 = \ell(T_0) = 2K + 2\),
and \(\ell(T_1) = \ell(T_2) = K + 2b + 1 + c \le 2K + 2\). Table 1 lists the lengths of
the remaining circles, grouped according to symmetry under reflection in the midpoint of
\(a_0\). Any 4-cycle takes two vertices from each half, and any 6-cycle omits three mutually
disjoint edges. All lengths shown are at least \(2K + 3\) (using \(c \ge 2\) if \(K\) is
odd). Since no single edge has length more than \(K\), it follows as before that any two
points are at distance at most \(2K < \ell(D)/2\).

\begin{table}[!ht]
\centering
\caption{Lengths of non-faces, and number of such circles, for the metric (9).}
\small
\begin{tabular}{@{}lc@{\qquad\qquad}lc@{}}
\toprule
Length of 4-cycles & Number & Length of 6-cycles & Number\\
\midrule
\(K+x+y+b\)&2&\(K+2x+2y+z\)&1\\
\(K+2x+c\)&1&\(K+x+y+z+b+c\)&2\\
\(x+y+z+b\)&2&\(K+2y+2b+c\)&1\\
\(2y+z+c\)&1&\(2x+2y+2b\)&1\\
&&\(2x+z+2b+c\)&1\\
\bottomrule
\end{tabular}
\end{table}

Set \(A = 0\), \(B = 1\) and \(L = b + \max\{x, z\}\). Then any pair of corners other than
the pair \(A, B\) is at distance at most \(L\). For instance, the same-part pairs \(02\),
\(04\) and \(24\) admit paths of lengths \(x + c\), \(z + b\) and \(x + b\) respectively,
and reflection gives the other same-part pairs. Further, for any corner \(C\),
\[
 d(A, C) + d(B, C) \le \max\{2x + c, z + 2b\} \le K + c + 3.\tag{10}
\]
For \(C = 2\) or 5 take the first alternative, and for \(C = 3\) or 4 the second. Hence any
point on \(AB\) is at distance at most \(K + (c+3)/2\) from any vertex, taking the mean of
the two paths via \(A\) and \(B\).

\begin{figure}[!ht]
\centering
\begin{tikzpicture}[v/.style={circle,draw,fill=white,inner sep=0pt,minimum size=13pt,font=\small},
 selected/.style={v,fill=black,text=white},every node/.style={inner sep=1pt}]
\begin{scope}[xshift=-3.25cm]
 \foreach \i in {0,...,4} \coordinate (p\i) at ({126-72*\i}:1.37cm);
 \draw[line width=.6pt] (p0)--(p1)--(p2)--(p3)--(p4)--cycle;
 \draw[line width=1.15pt] (p0)--(p2)--(p4)--(p1)--(p3)--cycle;
 \foreach \i in {0,...,4} \node[v] at (p\i) {\(\i\)};
 \node at (0,-1.82) {\small \(K_5\), boundary \(D\) in bold};
\end{scope}
\begin{scope}[xshift=3.25cm]
 \foreach \i in {0,...,5} \coordinate (q\i) at ({90-60*\i}:1.37cm);
 \foreach \i/\j in {1/2,4/5,0/3,1/4,2/5} \draw[line width=.6pt] (q\i)--(q\j);
 \foreach \i/\j in {0/1,2/3,3/4,5/0} \draw[line width=1.3pt] (q\i)--(q\j);
 \foreach \i in {0,3} \node[selected] at (q\i) {\(\i\)};
 \foreach \i in {1,2,4,5} \node[v] at (q\i) {\(\i\)};
 \node at (0,-1.82) {\small \(K_{3,3}\), cut of \(\{0,3\}\) in bold};
\end{scope}
\end{tikzpicture}
\caption{The examples of \S4.1 and 4.2. On the right, \(D\) is the perimeter, and the four bold edges are increased by \(d\). Only labelled points are vertices.}
\end{figure}

\subsection{Common properties}

In either case, filling in the faces leaves a \(M\)öbius band, with interval links and
boundary \(D\). Hence it has Euler characteristic 0. Both expressions for \(\beta\) are zero
on the faces and unity on \(U\). Further, \(\beta\) takes absolute value at most 2 on any
circle, and equals \(\pm 2\) only on \(\pm D\), since it would be necessary to traverse all
the \(b_i\) (resp. all the \(a_i\)) in the same direction.

\statement{Lemma 4.1.}Let \(\beta  : \Lambda  \to \mathbb{Z}\) be surjective. Let
\[
 m = \min \ell(C),\qquad \rho  = \min \ell(C)/|\beta(C)|
\]
the minima being over all simple circles \(C\) of non-zero winding. If \(\ker \beta\)
is generated by retract circles of length less than \(m\), then \(\mathcal{R} = \ker \beta\) if \(\rho  < m\), and \(\mathcal{R} = \Lambda\) if \(\rho  = m\).

\step{Proof.}By Lemma 2.1 any calibration of a circle of non-zero winding vanishes on the
assumed generators, so is a non-zero integer multiple \(k\beta\) of \(\beta\). Hence \(m \le |k|\ell(C) \le \rho\). If \(\rho  = m\), a non-zero-winding circle of length \(m\) has
winding \(\pm 1\), and so is calibrated by \(\pm \beta\), completing \(\ker \beta\) to
all of \(\Lambda\).

From the preceding discussion, for both metrics on \(K_{3,3}\), all non-faces are longer
than all faces and than \(\ell(D)/2\). For \(K_5\), the same is true of shortest circles of
non-zero period, since any chord divides a longer circle into two shorter circles, at least
one of non-zero period. Finally, for all three metrics, each face is the unique shortest
circle containing its corresponding private edge \(b_i\) (on \(K_5\)) or \(a_i\) (on
\(K_{3,3}\)), and so retracts. Hence, in all cases,
\[
 \rho  = \ell(D)/2 < m,\qquad \mathcal{R} = \ker \beta ,\qquad Q \cong \mathbb{Z}.\tag{11}
\]
Naturally, subdividing any edge into several positive lengths summing to the original length
makes no difference to the metric. The flow on any oriented path replacing an edge is
constant, so all periods are unchanged.

\section{Subdivided edges}

We shall refer to the original vertices as the corners. Each path replacing an edge of one
of the graphs of \S4 will be called a branch. We must first ensure that the differences of
tied shortest returns have zero winding, as in Theorem 3.1, and then bound the required edge
lengths. These are separate requirements, since even an arbitrarily long added edge can
impose a relation through a tie.

\statement{Lemma 5.1.}Let \(\beta , \rho\) be as in Lemma 4.1, on a connected graph \(H\)
with integral edge lengths. Suppose that, for all integral flows \(z\), \(\beta(z) \equiv \sum_e w_e z_e \bmod 2\). Then if \(P, Q\) are shortest paths between the same ordered pair
of vertices, of length less than \(\rho\), \(\beta(P - Q) = 0\).

\step{Proof.}The congruence and equality of the two path lengths imply that \(\beta(P - Q)\) is even, and by the proof of Lemma 2.1, \(\rho |\beta(P - Q)| \le N(P - Q) \le 2\ell (P) < 2\rho\).

This congruence may be checked with respect to any integral basis. For the first metric on
\(K_{3,3}\), all \(T_i\) have even length and \(\ell(U) = 4r + 3 + 2d\); for the second,
all faces have even length and \(\ell(U) = 2K + 2b + 1\). The bounds on diameters therefore
imply that differences of tied shortest paths between vertices of a subdivision have zero
winding. For \(K_5\) it suffices to consider the following.

\statement{Lemma 5.2.}Let an \(H\)-path be a path between two distinct vertices of \(H\),
with no other vertex or edge of \(H\). If \(G\) contains no subdivision of \(K_{3,3}\), and
\(H\) is a subdivision of \(K_5\), then the ends of any \(H\)-path lie on a common branch.

\step{Proof.}This is the contrapositive of Asano's shortcut criterion [3, Proposition 1].
For completeness we give a short proof. Suppose the conclusion fails. Then some endpoint
\(x\) is an internal point of a branch \(ab\). If the other end is \(c\) or lies on a branch
\(ac\), complete to a path to \(c\) if necessary. Together with branches to the remaining
two corners \(d\) and \(e\), this gives a subdivision of \(K_{3,3}\) with parts \(a\), \(b\),
\(c\) and \(x\), \(d\), \(e\). If instead the other end \(y\) lies in the interior of a
branch \(cd\), we similarly obtain parts \(a\), \(b\), \(y\) and \(c\), \(d\), \(x\). These are
all possibilities.

We next consider vertices other than those of the subdivision \(H\). Assume \(H\) has one of
the metrics described in \S4, subdivided into integral lengths. A pair of vertices of \(H\)
will be called attached if they are the ends of an \(H\)-path. Assume that attached pairs
are at distance at most \(R\) in \(H\), and that the difference of any two shortest paths
between them has zero winding, for some integer \(R \ge 1\). Let
\[
 v = \text{number of vertices of } H,\qquad f = n - v,\qquad s(f) = \min\{f, 2\lfloor f/3\rfloor  + 1\}.
\]
A forest rooted on \(H\) gives the immediate bound \(R + f\). We shall reduce the second
term by about a third. Intuitively, any two long paths back to \(H\) will have much in
common, and so one further edge will give short paths for all of them. However, this edge
may shorten some existing paths, so we must consider its effect separately.

\statement{Lemma 5.3.}Let \(F\) be a breadth-first forest rooted at all vertices of \(H\),
with all edges of unit length. Fix a real bound \(T \ge R\) and, for each remaining edge,
let \(t\) be the number of edges of \(F\) in a shortest return between its endpoints in the
graph formed by \(H\) and \(F\). Suppose that whenever such a return has length greater than
\(T\) we have
\[
 R + 1 \le T,\qquad t > 2f/3 + 1,\qquad 2t \ge 2f + R + 1 - T,\tag{12}
\]
Then \(H\) may be completed to a witness, with all edges other than those of \(H\) of length
at most \(T\). In particular, this is always possible taking \(T = R + s(f)\). Any edges
added at the final application of Theorem 3.1 may be given arbitrary lengths of at least
\(\lfloor T\rfloor\).

\step{Proof.}Perform breadth-first search simultaneously from all vertices of \(H\). Retain
one edge from the previous level for each vertex outside \(H\), to form a forest \(F\).
There are \(f\) such edges, all of length one. Let \(Y\) be the union of \(F\) and \(H\),
\(\pi x\) be the root of \(x\), and \(h_x\) its depth. Neighboring vertices differ in height
by at most one. Collapsing each tree to its foot preserves \(H_1\) and the subgroup
generated by retract circles. If \(xy\) is any remaining edge, then
\[
 d_Y(x, y) \le h_x + h_y + R.\tag{13}
\]
If the roots of \(x\) and \(y\) are different, then they are attached via paths in \(F\)
together with \(xy\); otherwise there is a path in \(F\) joining \(x\) to \(y\).

An edge \(xy\) will be called long if \(d_Y(x, y) > T\). If no edges are long, Theorem 3.1
is applicable, as the forest portions of shortest returns are forced and differences of
shortest returns have zero winding by the hypothesis on attached pairs. So assume there is a
long edge \(g = ab\), and assign length \(R + 1\) to \(g\). Let \(Z\) be obtained from \(Y\)
by adjoining \(g\). Then all other return distances in \(Z\) are at most \(T\). Given a long
edge \(xy\), truncate the two forest portions of a shortest return in \(Y\), if the roots
agree, so that they end at the lowest common ancestor of \(x\) and \(y\). The two portions
are therefore disjoint, with total size \(t\) and sizes differing by at most 1. In
particular, each has size greater than \(f/3\) by (12). For the unconditional choice \(T = R + s(f)\), any long edge has \(t \ge s(f) + 1\) and \(s(f) < f\), so each portion has at
least \(\lfloor f/3\rfloor  + 1\) edges. Consider the two forest portions arising from a
shortest return of \(g\), and similarly for some other long edge \(xy\). Each will intersect
one of the other pair in at least one edge, as three mutually disjoint subsets of \(F\) of
size at least \(\lfloor f/3\rfloor  + 1\) are impossible. Also, no upward path can share an
edge with both members of either pair. We may therefore assume \(x\) and \(y\) correspond
respectively to \(a\) and \(b\), and that each pair of corresponding forest portions shares
an edge.

It follows that the unique path in \(F\) joining corresponding endpoints lies entirely in
the symmetric difference of the corresponding pair of forest portions. If the total sizes of
the portions for \(g\) and xy are \(t_g\) and \(t_{xy}\), respectively, the sum of the
lengths of the two such paths is at most \(2f - t_g - t_{xy}\), since the total size of the
two symmetric differences is twice the size of the union of all four forest portions minus
\((t_g + t_{xy})\). Thus a route via \(g\) in \(Z\) has length at most
\[
 R + 1 + 2f - t_g - t_{xy} \le T,
\]
using (12). When \(T = R + s(f)\), the same bound follows from \(2f - 1 \le 3s(f)\), as is
easily checked according as \(f\) is 0, 1 or 2 \(\operatorname{mod} 3\). All other return distances in
\(Z\) are no greater than those in \(Y\). Since all return distances are integers, this
proves the asserted bound with rounding down.

It remains to show that \(g\) preserves the obstruction. Retract each tree of \(F\) to its
root, and map \(g\) at constant speed along some shortest path from \(\pi a\) to \(\pi b\)
in \(H\), or map it constantly if these are equal, fixing \(H\) pointwise. This gives a
non-expansive retraction \(p\) of \(Z\) onto \(H\). Set \(\widetilde{\beta} = \beta p_*\).
By the edge-coordinate test, \(g\) together with any shortest return in \(Y\) forms a
retract circle \(C_g\), although \(g\) may reduce some return distances in \(Y\). However,
\(C_g\) will have zero period by the hypothesis on differences of tied shortest paths in
\(H\). Hence subtracting an appropriate multiple of \(C_g\) from any integral flow leaves
the period unchanged and kills the \(g\)-coordinate. The faces together with \(C_g\)
therefore generate \(\ker \widetilde{\beta}\); and the face retractions extend to
\(Z\) by composition with \(p\).

Now let \(C\) be any retract circle of non-zero period. The image under \(p\) contains a
circle of non-zero period, so \(\ell(C) \ge m\). It cannot lie in \(Y\), by restriction of
the retraction. Also its return off \(g\) is not shortest in \(Y\), since all shortest
returns have the same projected period. So \(\ell(C_g) < \ell(C)\), and any calibration of
\(C\) annihilates \(C_g\) and the faces. It is thus a non-zero integer multiple of
\(\widetilde{\beta}\), contradicting evaluation on \(D\) and \(\ell(C) \ge m > \ell (D)/2\). So \(\mathcal{R}(Z) = \ker \widetilde{\beta}\).

\step{Returns with ties.}Let \(xy\) be any other edge. Any shortest return in \(Z\) maps to
a shortest path between the roots, apart from possible constant stretches. If it does not
use \(g\) there is nothing to prove. Otherwise write it as \(x \leadsto  a, g, b \leadsto y\). If both stretches remain in their own trees, we are done. If the first reaches \(H\),
it has length at least \(h_x + h_a + d_H(\pi x, \pi a)\), so the whole return has length at
least
\[
 h_x + h_a + d_H(\pi x, \pi a) + R + 1 + d_Y(b, y) \ge h_x + h_y + R + d_H(\pi x, \pi a),
\]
using \(h_b \le h_a + 1\) and \(h_y \le h_b + d_Y(b, y)\). So equality must hold
throughout by (13). In particular \(\pi x = \pi a\) and the final stretch consists only of
downward tree edges, so that also \(\pi y = \pi b\). The other case is similar. The
differences of tied shortest returns therefore lie in \(\ker \widetilde{\beta}\), and
Theorem 3.1 applies. \hfill\(\square\)

\step{Lengths between points attached to \(H\).}By the count of a branch we mean the number
of edges of \(G\) which it contains, independently of their metric lengths. For a fixed type
of subdivision, choose \(H\) with least possible maximum branch count, say \(K\), and let
\(J\) be the next greatest count, with repetition. An external path cannot bypass too much
of the longest branch, since it would then yield a more favourable choice of \(H\). We may
similarly slide the corners around in the bipartite case.

\statement{Lemma 5.4.}Let \(H\) be as in the preceding paragraph, subdividing \(K_{3,3}\),
\(K > 2J\), and let \(AB\) be a branch of count \(K\). Let \(p, q'\) be the ends of an
\(H\)-path with \(h < K - J\) edges.

\begin{enumerate}\setlength{\itemsep}{0pt}\setlength{\parsep}{2pt}

\item If \(p\) and \(q'\) both lie on \(AB\), the count of the subpath between them is at most \(h\);

\item if \(p\) is internal on \(AB\) and \(q'\) off \(AB\), then \(q'\) is a corner; if adjacent to \(A\) in the core, the count from \(p\) to \(B\) is at most \(J\), and similarly at \(B\);

\item \(p\) and \(q'\) are not on two branches from \(A\) and \(B\) respectively, other than \(AB\), internal on or coinciding with their respective corners.

\end{enumerate}

\step{Proof.}In 1., replacing this subpath, if its count exceeded \(h\), would reduce the
unique largest branch count. In 3., omit \(AB\) and slide \(A\) and \(B\) to \(p\) and
\(q'\), leaving any corner which is an end fixed. The original \(H\)-path becomes a branch,
and any other branch uses at most two old branches each of count at most \(J\). Thus all
branch counts are less than \(K\).

For 2., first let \(q'\) be internal on a branch \(CD\) disjoint from \(AB\), with \(C\) and
\(D\) adjacent to \(A\) and \(B\) respectively. Let \(E\) and \(F\) be the remaining
neighbours of \(A\) and \(B\) respectively. Omit \(EF\) and suppress \(E\) and \(F\). Then
\(AED\), \(BFC\), the split branches and the given \(H\)-path give a subdivision of
\(K_{3,3}\) with parts \(\{A, B, q'\}\), \(\{C, D, p\}\), each branch of count less than
\(K\).

So let \(q'\) lie on \(AC\), perhaps equal to \(C\). Let \(i\) be the count from \(A\) to
\(p\). Slide \(A\) to \(p\), so that the branches at \(A\) become \(pB\), the given path
extended to \(q'C\), and \(pAE\), where \(E\) is the third neighbour of \(A\). Only the last
can have count at least \(K\), so \(K - i \le J\). If \(q'\) is not \(C\), slide \(A\) to
\(q'\), the branches now being \(q'C\), \(q'AE\) and the given path extended to \(pB\). All
have count less than \(K\), as \(h + K - i \le h + J < K\). These two cases are illustrated
in Figure 2. \hfill\(\square\)

\begin{figure}[!ht]
\centering
\begin{tikzpicture}[thick, dot/.style={circle,fill,inner sep=1.7pt},every node/.style={font=\small}]
\foreach \shift in {0,7.05}{
\begin{scope}[xshift=\shift cm]
\coordinate (A) at (0,1.95); \coordinate (B) at (3.9,1.95);
\coordinate (C) at (0,0); \coordinate (E) at (0,2.95);
\coordinate (p) at (2.05,1.95); \coordinate (q) at (0,0.84);
\ifdim\shift pt=0pt
 \draw[line width=1.45pt] (E)--(A)--(p)--(B) (q)--(C);
 \draw[semithick,dotted] (q)--(A);
 \node at (2.0,-.53) {Move \(A\) to \(p\)};
\else
 \draw[line width=1.45pt] (E)--(A)--(q)--(C) (p)--(B);
 \draw[semithick,dotted] (A)--(p);
 \node at (2.0,-.53) {Move \(A\) to \(q'\)};
\fi
\draw[line width=1.2pt,dashed] (q) to[out=0,in=-90] (p);
\foreach \nodeid in {E,A,C} \node[dot,label=left:\(\nodeid\)] at (\nodeid) {};
\node[dot,label=left:\(q'\)] at (q) {};
\node[dot,label=above:\(p\)] at (p) {};
\node[dot,label=right:\(B\)] at (B) {};
\node at (1,2.28) {\(i\)};
\node at (3.1,2.28) {\(K-i\)};
\node at (1.6,.56) {\(h\)};
\end{scope}}
\end{tikzpicture}
\caption{Two possible moves in Lemma 5.4 when \(q'\) lies inside \(AC\).}
\end{figure}
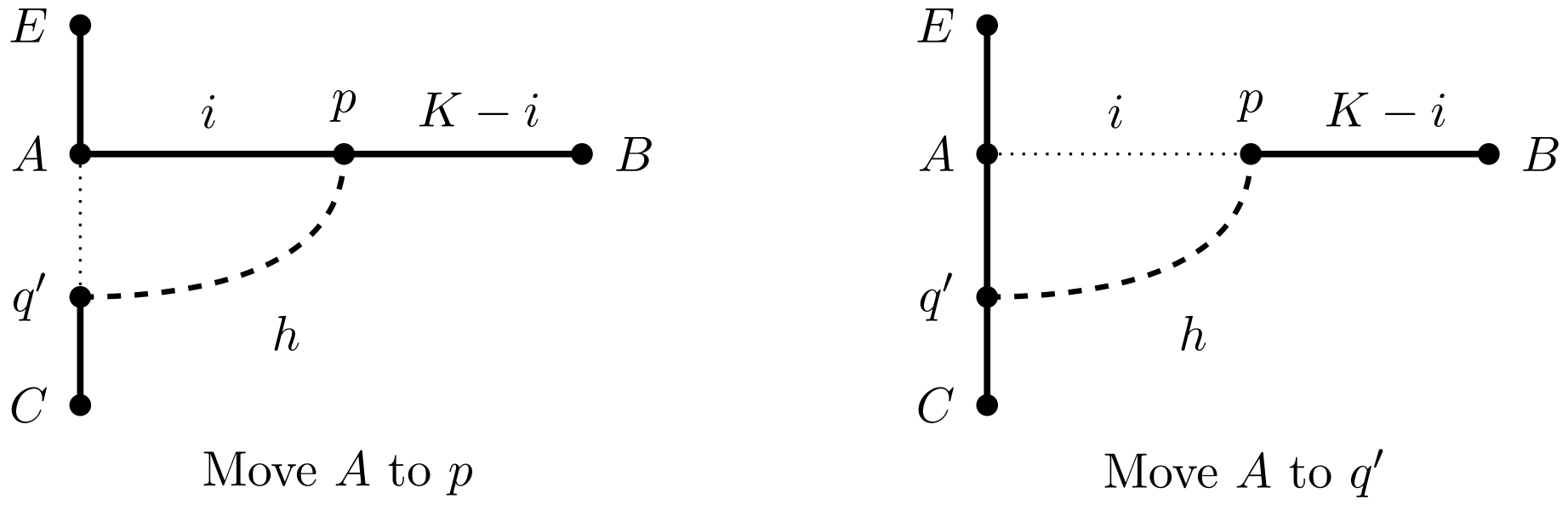

\statement{Lemma 5.5.}Let \(K, J, r, q\) be the four greatest branch counts, in descending
order, for a subdivision \(H\) of \(K_{3,3}\) minimizing \(K\). Assume
\[
 K > 4J - r + 4q + 3.\tag{14}
\]
Set \(P = J + r\) and \(U_0 = 4(K + P + q + 2)/5\). Then integer segment lengths can be
assigned such that

\begin{enumerate}\setlength{\itemsep}{0pt}\setlength{\parsep}{2pt}

\item no segment, and no distance between vertices, exceeds \(U_0\), \(R = \lfloor K + 3 + P/2\rfloor\) respectively;

\item the ends of any \(H\)-path with \(h < K - J\) edges are at distance at most \(\max\{U_0 - 1, h\}\);

\item the core satisfies (11), and all differences of shortest paths with common ends have zero winding.

\end{enumerate}

\step{Proof.}Denote the longest branch by \(AB = a_0\) as in (9). Define
\[
 b_* = \lfloor (K + 2)/4\rfloor ,\qquad b = \max\{b_*,r\},\qquad c = \text{least }j \ge q,\ j \not\equiv K \pmod 2.
\]
Then \(K \ge 11\), \(3r + 4q + 3 < K\), \(3J < K\) and \(q + 1 \le b_*\), so \(c \le b\),
\(3b \le K\) and \(x, y, z \ge J\). We may assume a branch of count \(J\) lies on the
perimeter, and \(b_2\) avoids the three longest branches. There are four edges to choose for
\(b_2\), disjoint from \(AB\). If a second longest meets \(AB\), one end of \(b_2\) may be
chosen on it, so it lies on the perimeter, leaving two choices, one at most excluded by the
third longest. Otherwise \(b_2\) may avoid both. So all lengths may be chosen at least as
great as the corresponding number of edges.

Each other branch of count \(j\) is assigned \(j\) integer segment lengths, all unit except
perhaps one central segment. So any internal vertex is at distance at most \(\lfloor j/2\rfloor\) from an end. All segments of \(AB\) are unit. We shall show that
\[
 L + J \le U_0 - 1,\tag{15}
\]
where \(L = \max\{x + b, K + 2 - b\}\). For \(b = b_*\), simple estimates give \(L \le 3K/4 + 9/4\), and increasing \(b\) to \(r\) increases \(L\) by at most \((r - b_*)_+ \le r/4\). Hence
\[
 U_0 - L - J \ge (K - 4J)/20 + 11r/20 + 4q/5 - 13/20 > r/2 + q - 1/2 \ge 1.
\]
So all segments off \(AB\) are of permitted length.

Two vertices off the interior of \(AB\) may be replaced by nearby corners at total cost at
most \(P/2\), or considered directly if on the same branch. The distance between corners is
at most \(L\), unless they are \(A\) and \(B\), in which case it is at most \(K\). But by
Lemma 5.4 3. this cannot occur if \(h < K - J\), unless the vertices are \(A\) and \(B\).
Any vertex of \(AB\) is at distance at most \(K + (c + 3 + J)/2\) from any vertex off
\(AB\), by (10); integrality gives the bound \(R\). If \(h < K - J\) and the vertex is
internal, Lemma 5.4(2) gives distance at most \(J + L\) via the other end. Finally, two
vertices on \(AB\) are at distance at most \(K\), and if \(h < K - J\) their distance is at
most \(h\) by Lemma 5.4(1). These give 1. and 2., using \(P/2 \le J\) and \(L \le K\), the
latter following from \(b \ge b_* \ge 3\) and \(3b \le K\). Assertion 3. follows from
Section 4 and Lemma 5.1. \hfill\(\square\)

\step{Summing the improvements.}It is convenient to combine certain estimates for both types
of core. The parameter \(h\) enters Lemma 5.5 because large distances between roots
correspond to long paths in the forests, with sufficient overlap to allow one further edge
to shorten all too-long returns. Thus \(U_0\) bounds lengths around the core, and \(4f/5\)
bounds the rest.

\statement{Lemma 5.6.}Let \(K > 3J + 2 + 2f/3\), \(J \ge 1\), \(P \ge J\) and \(q \ge 1\). Set
\[
 U_0 = 4(K + P + q + 2)/5,\qquad T = U_0 + 4f/5,\qquad R = \lfloor K + 3 + P/2\rfloor .
\]
Assume the conditions on pairs attached to \(H\) of Lemma 5.3, with this value of \(R\). If
all \(H\)-paths with \(h < K - J\) edges have ends at distance at most \(\max\{U_0 - 1, h\}\), then the remaining lengths may be chosen at most \(T\).

\step{Proof.}If \(f < K/2\), all \(H\)-paths have at most \(f + 1 < K - J\) edges, and \(f + 1 \le U_0 - 1\). Apply Lemma 5.3 with \(R\) replaced by \(\lfloor U_0 - 1\rfloor\) and
\(s(f) \le 2f/3 + 1\).

So let \(f \ge K/2\). Then \(R + 1 \le T\), as \(T - R \ge K/5 + 3P/10 + 4q/5 - 7/5\) and
\(K \ge 8\). Let there be a return of length greater than \(T\) in the unit length
construction. If its roots are distinct, its two forest portions and the corresponding
remaining edge determine an \(H\)-path of \(t + 1\) edges. So at least one of
\[
 t > 4f/5 + 1,\qquad 2t > T - 1,\qquad t \ge K - J - 1
\]
holds; if the roots coincide, \(t > T\). In each case \(t > 2f/3 + 1\), using \(K > 3J + 2 + 2f/3\) for the second and third. To verify the final inequality of (12), subtract \(2f + R + 1 - T\) from \(2t\). The lower bounds are respectively
\[
 \begin{gathered}
- K/5 + 2f/5 + 3P/10 + 4q/5 - 2/5,\\
3K/5 - 2f/5 + 11P/10 + 8q/5 - 9/5,\\
9K/5 - 6f/5 - 2J + 3P/10 + 4q/5 - 22/5,
\end{gathered}
\]
the first positive as \(2f \ge K\), the others positive by the assumed bound on \(K\). So
Lemma 5.3 applies. \hfill\(\square\)

\step{Proof of the Main Theorem.}One direction is Corollary 2.3. For the converse, use
Kuratowski's theorem, giving priority to a subdivision \(H\) of \(K_{3,3}\). Let \(v\) be
its order and \(f = n - v\). We may choose different subdivisions to establish the two
bounds in (1), retaining the better witness.

\step{Bipartite core.}As before, choose \(H\) with least \(K\). Counting internal vertices,
\(v \ge K + J + r + q + 2\). First take the cut metric, with \(d = \max\{0, K - r - 1\}\).
Two longest branches may be chosen as cut edges, \(01\) and \(05\) if they meet, \(01\) and
\(32\) if not. So all may be split into positive integral lengths, no segment or distance
exceeding
\[
 R_0 = \max\{K, r + 1\} + r \le v - 3.
\]
By parity and Lemma 5.3 the bound is \(R_0 + s(f) \le n - 3\). If \(R_0 + s(f) > 4n/5\),
then \(K > r\) and, using \(s(f) \le 2f/3 + 1\) and the lower bound on \(v\),
\[
 K > 4J - r + 4q + 3 + 2f/3.
\]
So Lemmas 5.5 and 5.6 apply, with \(P = J + r\), giving lengths at most \(T \le 4n/5\).

\step{Five-vertex core.}If \(G\) contains no subdivision of \(K_{3,3}\), choose a
subdivision \(H\) of \(K_5\). By Lemma 5.2 each attached pair lies on one branch. By
strictness of the triangles, this and any subpath are uniquely shortest. To prove the bound
\(\max\{3, n - 3\}\), take \(v\) as large as possible and \(A = \max\{2, K\}\), \(X = M = A + 1\) as in (6). To facilitate the next argument, if \(K = 2\) take \(A = 3\) for \(v \ge 7\), and let the unique subdivided branch be a diagonal for \(v = 6\). For \(K \ge 2\), \(A + 1 \le v - 3\), so Lemma 5.3 applies. For \(K = 1\), maximality of \(v\) implies that any
\(H\)-path must be a single edge, as otherwise it could replace the branch between its ends.
So returns with distinct roots in the unit length case have length at most 3, and those with
equal roots at most \(f\). So Theorem 3.1 applies directly.

To improve this if \(4n/5 < n - 3\), take \(K\) as small as possible, so \(v \ge K + J + 3\). For \(K \le 3\) the obvious lengths give \(4 + s(f) \le 4n/5\), as \(n > 15\) and \(f \le n - 5\). For \(K \ge 4\) take first \(A = K\), \(X = M = K + 1\). If \(K + 1 + s(f) > 4n/5\), then \(K > 4J + 2 + 2f/3\). Denote the longest branch by \(b_0\) and take
\[
 X = K,\qquad A = \lceil K/2\rceil  + 1,\qquad M = \lfloor (K + A)/2\rfloor  + 1.
\]
Then (6) holds, \(A \ge J\) and \(M \le (3K + 7)/4\). Divide \(b_0\) into unit segments.
An attached pair on it is at distance at most the count \(h\) of its external path, by the
choice of \(K\). All other branches have metric length at most \(M \le U_0 - 1\), with \(P = J\) and \(q = 1\). Lemma 5.6 completes the proof.

All budgets may of course be rounded down. In each case the quotient map on \(H_1(G; \mathbb Z)\) is split by \([U]\), so \(H_1(G; \mathbb{Z}) = \mathcal{R}_w(G) \oplus \mathbb{Z}[U]\).
Tensoring with any field gives the required codimension, since the retract circles generate
the image of \(\mathcal{R}_w(G)\) over that field. \hfill\(\square\)

\subsection{Necessity of the shortest-path term}

Take \(A = 3\), \(X = M = 4\) on \(K_5\). Then the triangle \(0130\) has winding 1 and is
isometric by the strict triangle inequalities. Split \(13\) with the new vertex at distance
\(5/2\) from 1. Both arcs of the triangle from 0 to this vertex have length \(11/2\). Add an
edge of length 9 between 0 and the new vertex. Both resulting return circles retract, and
their difference kills the cyclic quotient by (4). Double all lengths to obtain an integral
example.

\subsection{Stability}

\statement{Proposition 5.7.}Any connected nonplanar graph of order \(n\) admits integral
lengths \(1 \le w^{*}_e \le \min\{n - 2, B_n + 1\}\) such that if
\[
 \Vert w - w^{*}\Vert _\infty  < 1/\max\{7, n + 1\},
\]
then \(Q_w(G) \cong \mathbb{Z}\), and the retract circles span a subspace of codimension one
over any field. If \(G\) contains a subdivision of \(K_{3,3}\), the radius may be taken to
be \(1/n\).

\step{Proof.}For \(n \ge 6\), with one exception to be considered later, proceed as far as
\(Y\) or \(Z\) and set all remaining lengths equal to \(B_n + 1\). We verify that the
required strict inequalities at these central values persist under perturbation. We count
the number of edges on which the quantities compared may differ.

\step{Shortest paths persist.}In any fixed subgraph, any shortest path with the new lengths
was shortest centrally. Otherwise, let \(uv\) be the first edge on which it has positive
slack \(d(u) + w^{*}_{uv} - d(v)\), \(d\) being distance from the initial vertex with the
old lengths. Compare with a centrally shortest path to \(v\), beginning at the last vertex
common with it before reaching \(v\). The final two subpaths are disjoint apart from their
ends and together contain at most \(n\) edges. Adding their slacks, the former exceeds the
latter by at least 1 centrally, and remains strictly longer under the stated perturbations.
Contradiction.

\step{Lengths around the core.}For \(K_{3,3}\), a face and nonface differ on at most \(v\)
segments, as their symmetric difference has even degrees in a graph of maximum degree 3. So
the required inequality persists. For a nonface \(C\), \(2\ell(C) - \ell(D)\) was at least
2 centrally, since \(D\) has even length at the centre. The sum of the moduli of the
coefficients is at most \(6 + 2 \cdot  3 + 2(v - 6) = 2v\), the 6 edges around the perimeter
occurring once only and any other edge at most twice.

For \(K_5\) all branches remain uniquely shortest. A face may differ from a nonface triangle
\(S\) on at most \(6 + v - 5 = v + 1\) segments, and the previous paragraph applies to
chords. Centrally \(2\ell(S) - \ell(D) \ge 2A - X\), with sum of moduli of coefficients
at most \(7 + 2(v - 5)\), the 5 diagonals occurring with coefficient \(\pm 1\). The margin
is at least 2 for \(A \ge 3\) by our choices. If \(A = 2\), then \(v = 5\) or \(v = 6\)
with one vertex added to a diagonal. In these cases the sum of moduli is at most \(v + 2 \le \max\{7, n + 1\}\), except when \(v = n = 6\). So in each case the tests for private edges
and Lemma 4.1 imply (11).

\step{Completion.}As before the forests retract to \(H\). If \(g\) was added, its length
exceeded the distance between its roots by at least 1 centrally. This is compared with at
most \(n\) edges and so persists. Moving \(g\) along any shortest path between its roots,
persistence and the original zero-winding tie condition give the same
\(\widetilde{\beta}\). Similarly, by persistence in \(Y\), all shortest returns for \(g\)
give period zero. The calibration argument for a hypothetical retract circle of non-zero
period in Lemma 5.3 applies unchanged. Finally, all other edges still strictly exceed some
centrally shortest return, containing at most \(n - 1\) edges. By persistence in \(Y\) or
\(Z\), all differences of tied shortest returns have zero period, and Theorem 3.1 applies.

For the exceptional case \(K_5\) with \(v = n = 6\), regard the split branch as on the
perimeter. Take \(A = 3\), \(X = M = 4\), splitting 3 as 1 and 2. Set all other added
lengths equal to 4. After perturbation choose shortest representatives of the diagonals. The
estimates of the core apply with radius \(1/7\). By Lemma 5.2, any other non-loop edge joins
two points of one branch, whose corresponding subpath is uniquely shortest in the core and
no longer than this extra edge, either by choice of representatives or by the original unit
margin. So Theorem 3.1 applies.

For \(n = 5\) take all perimeter lengths 2 and others 3, including extra copies. Choose a
shortest representative of each parallel class after perturbation. These form a \(K_5\)
within the required box, to which the previous argument applies. All other copies are weakly
redundant with unique returns, and loops have trivial returns. This completes the proof.
\hfill\(\square\)

\section{Exact obstruction on five vertices}

For general lengths on \(K_5\), let \(S_i = b_i + b_{i+2} + a_{i+4}\) be the remaining
triangles, so \(\beta(S_i) = 1\). Denote lengths of \(S_i, T_i, a_i, b_i\) by \(s_i, t_i, A_i, B_i\). The notation of Section 4 was adapted to produce a witness; now it must be
deduced from the given lengths. Triangles correspond one-to-one with edges, as complements
of their sets of vertices. We can thus identify an appropriate labelling from the set of
non-retract triangles.

\statement{Theorem 6.1.}For \(K_5\) the retract subgroup is a proper subgroup if and only if
all triangles are strict and, for some labelling,
\[
 \max\{\max_i t_i, \ell(D)/2\} < \min_i s_i.
\]
In this case the \(T_i\) are the only retract circles, and the quotient is \(\mathbb{Z}\).

\step{Proof.}Any edge of length at least that of a two-edge alternative between its ends may
be deleted to give a planar graph, so the retract circles generate the lattice by Corollary
2.3 and Theorem 3.1. Assume all triangle inequalities strict. Then a chord of any circle
with more than three edges is shorter than each of the two complementary arcs. So no such
circle retracts, and its class splits into two shorter circles. Hence any shortest circle of
non-zero period, for any functional, is a triangle.

Label each triangle by the edge joining its two omitted vertices. Given a cycle of 3 or 4
such labels, the shortest triangle or triangles so labelled retract. For 3, test against the
edge joining the other two vertices. For 4, let \(I\) and \(J\) be the two parts of the
four-cycle of labels, and give cochain increment 1 to edges oriented from the remaining
vertex towards \(I\) and 0 to others. Any oriented simple circle visits the remaining vertex
at most once, and so has period 0 or \(\pm 1\). So a triangle has non-zero period if and
only if it contains this vertex and one from each of \(I\) and \(J\), that is, omits an edge
between \(I\) and \(J\). These identify the required triangles. Applying the observation
about chords and Lemma 2.1 completes the proof.

Assume now that the quotient is non-trivial, and mark the labels of triangles with non-zero
image. Some are marked, as the triangles span. No vertex is incident with only one marked
edge, as the four triangles with incident labels sum to zero with suitable signs, as the
oriented faces of a tetrahedron. So some cycle is marked. By the preceding argument no cycle
of length 3 or 4 is so marked, even allowing all non-retract triangles. So there is a marked
5-cycle. No other non-retract triangle could occur, as its label would be a chord, giving a
3-cycle of non-retract labels. Label the five-cycle as the diagonals; its triangles \(S_i\)
are precisely the non-retract triangles. Each chord of the 5-cycle determines a 3- and a
4-cycle with the two complementary subpaths. Its triangle is the unique retract member of
each, and so the unique shortest of each. There can be no tie, as then a further triangle
would retract. Between them the two subpaths contain all \(S_i\). So \(\max_i t_i < m := \min_i s_i\).

Conversely, if this holds, each \(T_i\) retracts as the shortest circle containing \(b_i\).
Only \(\pm D\) has absolute winding greater than one, by Section 4. Also \(m = \min_i s_i\)
by the argument about chords, and \(\rho  = \min\{m, \ell(D)/2\}\). Lemma 4.1 gives both
directions and the quotient. \hfill\(\square\)

\statement{Proposition 6.2.}Replace one edge of \(K_5\) by a path of \(k \ge 1\) edges.
Then the least maximum positive integral edge length \(M'_k\) for which there is a proper
retract subgroup is \(\max\{3, \lceil 3(k + 1)/4\rceil \}\).

\step{Proof.}Denote the maximum length before suppressing vertices by \(M\). Suppression
does not alter the metric. In the notation of Theorem 6.1, \(2(B_i - A_{i+3}) = s_i + s_{i+3} - t_{i+2} - t_{i+3} > 0\). So some diagonal is longest, say \(B_0 = X \ge k\). Also
\(X \ge 3\), otherwise all \(A_i = 1\) and \(B_i = 2\), contrary to strictness. Only the
suppressed edge may exceed \(M\). If so it must be uniquely longest, and so is \(b_0\).
Either way,
\[
 4M \ge \sum_{i=1}^{4} B_i = s_1 + s_2 - A_0 - A_1 \ge 2X + A_0 + A_1 + 2 \ge 3(X + 1),
\]
as \(s_1, s_2 \ge t_0 + 1\) and \(A_0 + A_1 \ge X + 1\).

To attain this bound, take \(X = \max\{3, k\}\), \(A = \lfloor X/2\rfloor  + 1\), \(M = \lceil 3(X + 1)/4\rceil  = M'_k\). Give all perimeter edges length \(A\), \(b_0\) total
length \(X\), and all other diagonals length \(M\). Then \(A < M \le X < 2A\) and \(X + A < 2M\), so all triangles are strict, and
\[
 \max\{\max_i t_i, \ell(D)/2\} = \max\{X + 2A, X/2 + 2M\} < 2M + A = \min_i s_i.
\]
Finally divide \(X\) into \(k - 1\) unit segments and one of length \(X - k + 1 \le M\).
\hfill\(\square\)

\statement{Proposition 6.3.}For \(n = 5\), the greatest uniform open radius in Proposition
5.7, with integral centres of maximum coordinate at most 3, is \(1/7\).

\step{Proof.}For \(K_5\) with positive integral lengths at most 3, a proper retract subgroup
forces all \(A_i = 2\) and \(B_i = 3\) in the labelling of Theorem 6.1. For \(B_i > A_{i+3}\) implies \(A_j \le 2\) and \(B_j \ge 2\) for all \(j\). If \(A_i = 1\),
strictness implies \(B_{i-1} = B_i = 2\), and so \(A_{i+2} = A_{i+3} = 1\), contrary to
\(B_{i+2} < A_{i+2} + A_{i+3}\). Decrease the three edges of \(S_0\) and increase the other
three diagonals each by \(1/7\). Then \(2\ell(S_0) - \ell(D)\) decreases from 1 to 0. All
triangles remain strict, and all faces remain shorter than nonface triangles, the maximum
possible change being \(6/7\). So the retract circles generate the full lattice by Lemma
4.1. Thus no larger open radius works with the same integer bound at order five.
\hfill\(\square\)

\step{Remarks.}The example of Proposition 6.2 has \(n = k + 4\). As suppression does not
change the quotient, Theorem 6.1 shows that properness is equivalent here to an infinite
cyclic quotient. This establishes the lower bound of (2), and so
\[
 \frac34\le \liminf_{n\to\infty}\frac{W(n)}n \le \limsup_{n\to\infty}\frac{W(n)}n\le\frac45.
\]
For instance, \(73 \le W(100) \le 80\). The upper bound must allow for long external paths
with widely separated ends. The lower example has no external paths. Can such paths force a
larger asymptotic coefficient, or is one subdivided edge of \(K_5\) already asymptotically
extremal?

\end{document}